\documentclass[11pt]{amsart}
\usepackage[T1]{fontenc}
\usepackage[utf8]{inputenc}
\usepackage[polish,english]{babel}
\usepackage{lmodern}
\usepackage{amssymb}
\usepackage{csquotes}
\usepackage{array}

\usepackage[backend=biber,style=alphabetic,sorting=nyt]{biblatex}
\usepackage{hyperref}
\providecommand{\tightlist}{\setlength{\itemsep}{0pt}\setlength{\parskip}{0pt}}
\newcommand{\qedend}[1]{\leavevmode\unskip\penalty9999\hbox{}\nobreak\hfill\quad\hbox{#1}}
\newtheorem{theorem}{Theorem}[section]
\newtheorem{lemma}[theorem]{Lemma}
\newtheorem{proposition}[theorem]{Proposition}
\newtheorem{corollary}[theorem]{Corollary}
\newtheorem{mainthm}{Theorem}

\newtheorem{mainlem}[mainthm]{Lemma}
\theoremstyle{remark}
\newtheorem{remark}[theorem]{Remark}
\title[A rank-one analogue of Lenstra's constant]{Finite sets of reals whose distances lie in one geometric progression: a rank-one analogue of Lenstra's constant}
\author{Micha\l{} Przybylski}
\address{ORCID: \href{https://orcid.org/0009-0005-5170-917X}{0009-0005-5170-917X}}
\author{Leon Przybylski}
\begin{document}
\begin{abstract}
For \(x>1\) let \(N(x)\) be the largest size of a finite set \(S\subset\mathbb R\) such that all distances \(|s-t|\), \(s\ne t\), lie in one scaled progression \(c\,x^{\mathbb Z}\). We determine \(N(x)\) for every real \(x>1\). Let \(\rho\) be the plastic number (\(\rho^3=\rho+1\)) and \(\varphi\) the golden ratio. Then \(N(x)=5\) if \(x^d=\rho\) for some integer \(d\ge1\), \(N(x)=4\) if \(x^d=\varphi\) for some \(d\ge1\), \(N(x)=3\) if \(x^n-x^m=1\) for some integers \(n>m\ge0\) and \(x\) lies in neither family, and \(N(x)=2\) otherwise. In particular \(N(x)\le5\) for all \(x\). We also show that the extremal sets are unique up to maps \(t\mapsto b\pm x^jt\), and that the reflection is needed exactly for the plastic family and for three-point sets with unequal gaps. The values \(N(\varphi)=4\) and \(N(\rho)=5\) are already known from the work of Leutbecher and Martinet on Lenstra's constant; \(N(x)\) is the analogue of Lenstra's constant for the cyclic group \(\pm x^{\mathbb Z}\) instead of the full unit group. The key step is an elementary lemma: a real \(x>1\) is a common root of two distinct trinomials \(X^n-X^m-1\) if and only if \(x=\rho^{1/d}\) and the pairs are \((3d,d)\) and \((5d,4d)\). This removes the restriction \(x\ge1.05\) from a lemma of Campolina and Mailybaev and proves the conjecture in their Remark 2 on non-degenerate logarithmic lattices.
\end{abstract}
\maketitle

\begin{otherlanguage}{polish}
\section*{Streszczenie}
Dla \(x>1\) niech \(N(x)\) oznacza największą liczność skończonego zbioru \(S\subset\mathbb R\), w którym wszystkie odległości \(|s-t|\), \(s\ne t\), należą do jednego przeskalowanego ciągu \(c\,x^{\mathbb Z}\). Wyznaczamy \(N(x)\) dla każdej liczby rzeczywistej \(x>1\). Niech \(\rho\) będzie liczbą plastyczną (\(\rho^3=\rho+1\)), a \(\varphi\) złotą proporcją. Wtedy \(N(x)=5\), gdy \(x^d=\rho\) dla pewnej liczby całkowitej \(d\ge1\); \(N(x)=4\), gdy \(x^d=\varphi\) dla pewnego \(d\ge1\); \(N(x)=3\), gdy \(x^n-x^m=1\) dla pewnych liczb całkowitych \(n>m\ge0\), a \(x\) nie należy do żadnej z tych rodzin; w pozostałych przypadkach \(N(x)=2\). W szczególności \(N(x)\le5\) dla każdego \(x\). Pokazujemy też, że zbiory ekstremalne są jednoznaczne z dokładnością do przekształceń \(t\mapsto b\pm x^jt\), a odbicie jest potrzebne dokładnie w rodzinie liczby plastycznej i dla zbiorów trzypunktowych o różnych lukach. Wartości \(N(\varphi)=4\) i \(N(\rho)=5\) są znane z prac Leutbechera i Martineta o stałej Lenstry; \(N(x)\) jest odpowiednikiem stałej Lenstry dla grupy cyklicznej \(\pm x^{\mathbb Z}\) zamiast pełnej grupy jedności. Kluczowy jest elementarny lemat: liczba rzeczywista \(x>1\) jest wspólnym pierwiastkiem dwóch różnych trójmianów \(X^n-X^m-1\) wtedy i tylko wtedy, gdy \(x=\rho^{1/d}\), a pary wykładników to \((3d,d)\) i \((5d,4d)\). Usuwa to ograniczenie \(x\ge1{,}05\) z lematu Campoliny i Mailybaeva i dowodzi hipotezy z ich Uwagi 2 o niezdegenerowanych kratach logarytmicznych.
\end{otherlanguage}

\section{Introduction}\label{sec:1}

\subsection{The problem}

Fix \(x>1\) and \(c>0\). A finite set \(S\subset\mathbb R\) is \textbf{\((x,c)\)-admissible} if \(|s-t|\in c\,x^{\mathbb Z}\) for all \(s\ne t\) in \(S\). How large can an admissible set be?

Two points are always possible. Three points \(a<b<c'\) need \(x^p+x^q=x^r\), i.e.~a relation \(x^n-x^m=1\). The golden ratio gives the four points \(\{0,1,\varphi,\varphi^2\}\) and the plastic number gives the five points \(\{0,1,\rho,\rho^2,\rho^3\}\). We show that nothing else happens: up to taking \(d\)-th roots of \(\varphi\) and \(\rho\), these are the only bases with more than three points, and five is the absolute maximum.

\subsection{Main results}

Let \(\rho\approx1.3247\) be the real root of \(X^3=X+1\) and \(\varphi=(1+\sqrt5)/2\). Let \(N(x)\) be the largest size of an \((x,c)\)-admissible set (Section~\ref{sec:2}; it does not depend on \(c\)).

%

\begin{mainthm}\label{thm:A} For every real \(x>1\):

\begin{enumerate}
\def\labelenumi{\arabic{enumi}.}
\tightlist
\item
  \(N(x)=5\) if and only if \(x^d=\rho\) for some integer \(d\ge1\);
\item
  \(N(x)=4\) if and only if \(x^d=\varphi\) for some integer \(d\ge1\);
\item
  \(N(x)=3\) if and only if \(x^n-x^m=1\) for some integers \(n>m\ge0\) and \(x\) is in neither family above;
\item
  \(N(x)=2\) otherwise.
\end{enumerate}

In particular \(N(x)\le5\) for every \(x>1\). This answers Question~1 of \cite[\S8.8]{Przybylski2026GQ}: the supremum is a maximum, \(\sup_{x>1}N(x)=\max_{x>1}N(x)=5\), attained exactly on the family \(x^d=\rho\).

\end{mainthm}

%

\begin{mainthm}\label{thm:B} Fix \(x>1\), \(c>0\) and let
\[E=\begin{cases}\{0,1,\rho,\rho^2,\rho^3\}&\text{if }x^d=\rho\text{ for some }d\ge1,\\ \{0,1,\varphi,\varphi^2\}&\text{if }x^d=\varphi\text{ for some }d\ge1,\\ \{0,1,x^n\}&\text{if }T(x)=\{(n,m)\}\\ &\quad\text{and }x\text{ is in neither family}\\ &\quad\text{(i.e. }N(x)=3\text{, Lemma }\ref{r:4.3}),\\ \{0,1\}&\text{if no relation }x^n-x^m=1\text{ holds}.\end{cases}\]
Then \(S\) is an \((x,c)\)-admissible set of size \(N(x)\) if and only if \(S=b+\varepsilon\,x^{j}c\,E\) for some \(b\in\mathbb R\), \(\varepsilon\in\{\pm1\}\), \(j\in\mathbb Z\). The reflection \(\varepsilon=-1\) is needed exactly when \(x^d=\rho\), or when \(T(x)=\{(n,m)\}\) with \(m>0\) and \(x\) outside both families (Remark~\ref{r:8.1}). For \(x=\varphi\) the uniqueness of the four-point set is due to the first author \cite[Thm.~2$'$(ii)]{Przybylski2026GQ}. Item~4 of the proof of Theorem~B in Section~\ref{sec:8} gives an independent proof for every \(x\) with \(x^d=\varphi\), \(d\ge1\).

\end{mainthm}

Here \(T(x)\) is the set of relations, defined in Section~\ref{sec:2}. The key input is the following lemma about trinomials \(P_{n,m}:=X^n-X^m-1\).

%

\begin{mainlem}\label{thm:C} Let \(x>1\), and let \((n_1,m_1)\ne(n_2,m_2)\) be pairs of integers with \(n_i>m_i\ge0\). Then \(P_{n_1,m_1}(x)=P_{n_2,m_2}(x)=0\) if and only if there is an integer \(d\ge1\) such that \(x=\rho^{1/d}\) and \(\{(n_1,m_1),(n_2,m_2)\}=\{(3d,d),(5d,4d)\}\).

\end{mainlem}

The proof (Section~\ref{sec:3}) is elementary and uniform in \(x>1\). It uses no lower bound on \(x\) and no bound on the exponents. In particular, nothing in Sections~\ref{sec:3}--\ref{sec:8} uses the restriction \(x\ge1.05\) of \cite[Lemma~3]{CampolinaMailybaev2021}; this matters, since \(\rho^{1/d}\), \(\varphi^{1/d}\) and \(2^{1/n}\) lie in \((1,1.05)\) exactly for \(d\ge6\), \(d\ge10\) and \(n\ge15\).

\subsection{Relation to Lenstra's constant (framing)}

For a number field \(K\), \emph{Lenstra's constant} \(M(K)\) is the largest \(m\) for which there are \(\omega_1,\dots,\omega_m\in\mathcal O_K\) with all differences \(\omega_i-\omega_j\) (\(i\ne j\)) units \cite{Lenstra1977,LeutbecherMartinet1982}. Lenstra introduced it to prove that fields are Euclidean.

If \(N(x)\ge3\) and \(x^d\ne2\) for every \(d\ge1\), then \(x\) is a root of some \(X^n-X^m-1\) with \(m>0\), so it is an algebraic unit. (If \(x^n=2\), then \(N(x)=3\) but \(x\) is not a unit; a relation with \(m=0\) and one with \(m>0\) never hold for the same \(x\), by Lemma~\ref{r:4.3}.) After a normalisation, an admissible set lies in \(\mathbb Z[x]\subset\mathcal O_{\mathbb Q(x)}\), and all its differences lie in the cyclic group \(\pm x^{\mathbb Z}\). Thus

\[N(x)=M\bigl(\mathbb Q(x),\ \pm x^{\mathbb Z}\bigr),\]

where \(M(K,\Gamma)\) denotes the variant of Lenstra's constant in which differences must lie in a subgroup \(\Gamma\le\mathcal O_K^\times\) (Proposition~\ref{r:9.1}). Theorem A computes this \textbf{rank-one analogue of Lenstra's constant} for every cyclic group generated by a real unit \(x>1\) (among the \(x\) with \(N(x)\ge3\), the only non-units are \(x=2^{1/d}\), to which Proposition~\ref{r:9.1} does not apply). Compare the conjecture of Leutbecher and Martinet \cite[Conj.~6.1.7]{LeutbecherMartinet1982}: for fields of unit rank at most \(2\), up to finitely many exceptions, \(M(K)=7,5,4\) when \(K\) contains \(\mathbb Q(\zeta_7+\zeta_7^{-1})\), \(\mathbb Q(\rho)\) or \(\mathbb Q(\varphi)\), and \(M(K)\le3\) otherwise. Theorem A is an exceptionless statement of the same shape for cyclic groups. It neither implies nor follows from that conjecture.

\subsection{What is known and what is new}

\textbf{Known, and credited.}

\begin{itemize}
\tightlist
\item
  \(N(\varphi)=4\) and \(N(\rho)=5\). These follow from Leutbecher--Martinet \cite{LeutbecherMartinet1982}: \(M(\mathbb Q(\sqrt5))=4\) (§3.0) and \(M(K)=5\) for the cubic field of discriminant \(-23\) (Theorem 4.1.1, Table 1), together with the inequality \(N(q)\le M(\mathbb Q(q))\) (Proposition~\ref{r:9.1}). The upper bound \(5\) for cubic fields remains valid after Martinet's erratum \cite{Martinet2013erratum}; see Remark~\ref{r:9.5}. The extremal sequences \(0,1,x,x+1\) and \(0,1,x,x+1,x^2\) are Lenstra's \cite[Prop.~2.4]{Lenstra1977}, quoted in \cite[Prop.~3.1.2]{LeutbecherMartinet1982}. For \(\varphi\), the four-point bound and the uniqueness of the four-point set are also due to the first author \cite[Thm.~2$'$(ii), (iii)]{Przybylski2026GQ}.
\item
  The three-point criterion \(N(x)\ge3\iff x^n-x^m=1\) for some \(n>m\ge0\) (Corollary~\ref{r:4.2}). It is the triad criterion of Campolina--Mailybaev \cite[eqs. (3)--(4), Table~1(b)]{CampolinaMailybaev2021}.
\item
  Lemma C for the families \(X^n-X-1\), \(X^m-X^{m-1}-1\) (Aarts--Fokkink--Kruijtzer \cite{AartsFokkinkKruijtzer2001}, via Selmer \cite{Selmer1956} and Tverberg \cite{Tverberg1960}). Lemma C for roots \(x\ge1.05\), by a computer-assisted proof (Campolina--Mailybaev \cite[Lemma~3]{CampolinaMailybaev2021}).
\item
  The factorisation facts behind Proposition~\ref{r:3.3} and Lemma~\ref{r:3.4} are Ljunggren's theorem \cite[Thm.~3]{Ljunggren1960}, in the form of \cite[Lemma~4.1]{BoydMartinThom2015}; see Remark~\ref{r:3.6}. As we read \cite[Lemma~4.1]{BoydMartinThom2015}, it already gives Steps 1--2 of the proof of Lemma C, including the case \(\gcd(n,m)>1\). We give self-contained proofs. 
\end{itemize}

\textbf{New, as far as we know.}

\begin{itemize}
\tightlist
\item
  Theorem A for all \(x>1\): the cases \(x^d=\varphi\), \(x^d=\rho\) with \(d\ge2\), the ``only if'' directions, the split between \(N=3\) and \(N=2\), and the universal bound \(N(x)\le5\).
\item
  Theorem B (uniqueness of extremal sets, with the exact role of the reflection); for \(x=\varphi\) it is due to the first author \cite[Thm.~2$'$(ii)]{Przybylski2026GQ}. For \(x=\rho\) this uniqueness is not stated in \cite{LeutbecherMartinet1982} or \cite{Lenstra1977}, and the equivalence used there \cite[Def.~2.3.2]{LeutbecherMartinet1982} is coarser than the affine maps of Theorem B. As a consequence, the five-term exceptional sequences in \(\mathbb Q(\rho)\) are classified (Corollary~\ref{r:9.4}).
\item
  Lemma C for all exponents and all \(x>1\), as a statement. Given Ljunggren's theorem it is a short consequence; the additional input is Step 3 (\(d_1=d_2\)) and Step 5.
\item
  The resolution of Campolina--Mailybaev's Remark 2 (Theorem~\ref{r:10.1}).
\end{itemize}

\section{Notation and conventions}\label{sec:2}

Throughout, \(x>1\) and \(c>0\); \(\Gamma:=x^{\mathbb Z}\). The number \(\rho\) is the only root of \(X^3-X-1\) in \((1,\infty)\): the polynomial is negative at \(1\) and increasing on \([1,\infty)\). It is the only real root, since both local extrema of \(t^3-t-1\) are negative. The number \(\varphi\) is the positive root of \(X^2-X-1\); the other root is negative.

\textbf{Admissible sets and \(N(x)\).} Define
\[N_c(x):=\sup\{|S|:\ S\subset\mathbb R\text{ finite and }(x,c)\text{-admissible}\}\in\{2,3,\dots\}\cup\{\infty\}.\]
- \(S\mapsto S/c\) is a bijection from \((x,c)\)-admissible sets onto \((x,1)\)-admissible sets, so \(N_c(x)=N_1(x)=:N(x)\).
- Subsets of admissible sets are admissible, and \(\{0,c\}\) is admissible, so \(N(x)\ge2\).
- Sections~\ref{sec:3}--\ref{sec:7} show that every admissible set has at most \(5\) points. So \(N(x)\) is a finite maximum. An admissible set is \textbf{extremal} if it has \(N(x)\) points.
- Let \(\mathcal A_x\) be the group of maps \(t\mapsto b+\varepsilon x^jt\) with \(b\in\mathbb R\), \(\varepsilon=\pm1\), \(j\in\mathbb Z\). These maps preserve \((x,c)\)-admissibility and size.

\textbf{Relations.} Define
\begin{gather*}T(x):=\{(n,m)\in\mathbb Z^2:\ n>m\ge0,\ x^n-x^m=1\},\\ D(x):=\{m:\ (n,m)\in T(x)\text{ for some }n\}.\end{gather*}
Since \(t\mapsto x^t\) is strictly increasing, each \(m\in D(x)\) occurs with exactly one \(n\), written \(\nu(m)\). For \(\delta\in\mathbb Z\) with \(|\delta|\in D(x)\) put
\[\tau(\delta):=\begin{cases}\nu(\delta),&\delta\ge0,\\ \delta+\nu(-\delta),&\delta<0.\end{cases}\]
Then \(1+x^\delta=x^{\tau(\delta)}\). For \(\delta<0\) this reads \(1+x^\delta=x^\delta(1+x^{-\delta})=x^{\delta+\nu(-\delta)}\).

\textbf{Gap sequences} (with \(c=1\)). For \(S=\{s_0<\dots<s_k\}\), \(k\ge1\), with all consecutive gaps in \(\Gamma\), write \(s_i-s_{i-1}=x^{e_i}\) and \(\delta_i:=e_{i+1}-e_i\) (\(1\le i\le k-1\)). The tuple \((\delta_1,\dots,\delta_{k-1})\) is the \textbf{step sequence} of \(S\).

\begin{itemize}
\tightlist
\item
  \textbf{(G1)} \(S\) is admissible iff every window sum \(x^{e_i}+\dots+x^{e_j}\) lies in \(\Gamma\).
\item
  \textbf{(G2)} Two sets of the same size have the same step sequence iff one is the image of the other under a map \(t\mapsto b+x^jt\).
\item
  \textbf{(G3)} The map \(t\mapsto-t\) turns \((\delta_1,\dots,\delta_{k-1})\) into \((-\delta_{k-1},\dots,-\delta_1)\).
\item
  \textbf{(G4)} Consecutive points of an admissible \(S\) form an admissible set whose step sequence is a window of that of \(S\).
\end{itemize}

(G1) holds because each distance in \(S\) is exactly one window sum. For (G2): equal steps mean that the gap-exponent vectors differ by a constant \(j\), and one translation recovers the points.

\textbf{Polynomials.} \(P_{n,m}:=X^n-X^m-1\). For \(P\in\mathbb Z[X]\) with \(P(0)\ne0\) let \(\widetilde P:=X^{\deg P}P(1/X)\). For monic \(g\in\mathbb Z[X]\) with \(g(0)\ne0\) write \(g=C_g\,h_g\), where \(C_g\) is the product, with multiplicity, of the cyclotomic irreducible factors of \(g\), and \(h_g\) is the product of the others. \(\Phi_6=X^2-X+1\).

\section{\texorpdfstring{Lemma C: common roots of the trinomials $X^n-X^m-1$}{Lemma C: common roots of the trinomials X\textasciicircum n-X\textasciicircum m-1}}\label{sec:3}

%
 \emph{Standard facts used.} Gauss's lemma (monic factors over \(\mathbb Q\) of a monic integer polynomial have integer coefficients); unique factorisation in \(\mathbb Z[X]\); the minimal polynomial of a root of unity is cyclotomic; Eisenstein's criterion.

Fix integers \(n>m>0\), put \(k=n-m\) and \(f=P_{n,m}\). For \(P,Q\in\mathbb Z[X]\) with \(P(0)Q(0)\ne0\) we have \(\deg\widetilde P=\deg P\), \(\widetilde{\widetilde P}=P\), \(\widetilde{PQ}=\widetilde P\,\widetilde Q\), and
\[\widetilde f=1-X^{k}-X^{n},\]
\[f\widetilde f=-X^{2n}-X^{n+k}+X^{n+m}+3X^{n}-X^{m}+X^{k}-1. \tag{3.1}\label{eq:3.1}\]
Since \(0<m,k<n\), the only products of a monomial of \(f\) and a monomial of \(\widetilde f\) of degree \(n\) are \(X^n\cdot1\), \((-X^m)(-X^k)\) and \((-1)(-X^n)\), so the coefficient of \(X^n\) is \(3\). If \(m=k\), the terms \(\pm X^{n+m}\) and \(\pm X^m\) cancel, and the coefficient of \(X^n\) is still \(3\).

%

\setcounter{theorem}{0}\begin{lemma}\label{r:3.1} If \(f=AB\) with \(A,B\in\mathbb Z[X]\) monic of positive degree, then \(\widetilde A=\pm A\) or \(\widetilde B=\pm B\).

\end{lemma}

\emph{Proof.} Let \(W:=A\widetilde B\). Since \(A(0)B(0)=-1\), both constant terms are \(\pm1\). So \(W\) has degree \(n\), leading coefficient \(B(0)=\pm1\) and \(W(0)=A(0)\ne0\). Also \(W\widetilde W=A\widetilde B\,\widetilde A B=f\widetilde f\).

Write \(W=\sum_iw_iX^i\). The coefficient of \(X^n\) in \(W\widetilde W\) is \(\sum_iw_i^2\), which is \(3\) by \eqref{eq:3.1}. The \(w_i\) are integers, so \(W\) has exactly three nonzero coefficients, all \(\pm1\). Two of them sit at \(X^n\) and \(X^0\):
\[W=aX^n+bX^r+c,\qquad a,b,c\in\{\pm1\},\quad 0<r<n.\]
Expanding,
\[W\widetilde W=ac\,X^{2n}+ab\,X^{2n-r}+bc\,X^{n+r}+3X^n+bc\,X^{n-r}+ab\,X^{r}+ac. \tag{3.2}\label{eq:3.2}\]
Comparing with \eqref{eq:3.1} at \(X^{2n}\) gives \(ac=-1\). Put \(\varepsilon:=ab\); then \(bc=ac\,b^2/(ab)=-\varepsilon\). The terms of degree strictly between \(n\) and \(2n\) give
\[\varepsilon\left(X^{2n-r}-X^{n+r}\right)=X^{n+m}-X^{n+k}. \tag{3.3}\label{eq:3.3}\]
This identity also covers the case \(2n-r=n+r\), where terms of \eqref{eq:3.2} merge.

\begin{itemize}
\tightlist
\item
  If \(m\ne k\), the right side has two distinct monomials with opposite signs. So \(\varepsilon=1,\ r=k\), or \(\varepsilon=-1,\ r=m\).
\item
  If \(m=k\), the right side vanishes, so \(2n-r=n+r\), i.e.~\(r=m=k\), and both signs of \(\varepsilon\) remain possible.
\end{itemize}

In every case one of the following holds.

\begin{itemize}
\tightlist
\item
  \(\varepsilon=1,\ r=k\). Then \(b=a\), \(c=-a\) and \(W=a(X^n+X^k-1)=-a\widetilde f=-a\widetilde A\widetilde B\). Cancelling \(\widetilde B\ne0\) in \(\mathbb Z[X]\) gives \(\widetilde A=-aA\).
\item
  \(\varepsilon=-1,\ r=m\). Then \(b=c=-a\) and \(W=af=aAB\). Cancelling \(A\) gives \(\widetilde B=aB\). \qedend{$\square$}
\end{itemize}

%

\setcounter{theorem}{1}\begin{lemma}\label{r:3.2} If \(f(\alpha)=\widetilde f(\alpha)=0\), then \(u:=\alpha^m\) satisfies \(u^2+u+1=0\) and \(\alpha^k=-u\). In particular \(\alpha^{3m}=1\), so \(\alpha\) is a root of unity. Conversely, every root of unity that is a root of \(f\) is a root of \(\widetilde f\).

\end{lemma}

\emph{Proof.} Put \(v=\alpha^k\). Then \(uv-u-1=0\) and \(1-v-uv=0\). Adding gives \(u+v=0\), and substituting gives \(u^2+u+1=0\). Hence \(u^3=1\), i.e.~\(\alpha^{3m}=1\), using \(m>0\). Conversely, if \(\zeta\) is a root of unity with \(f(\zeta)=0\), then \(f(\zeta^{-1})=f(\overline\zeta)=\overline{f(\zeta)}=0\), so \(\widetilde f(\zeta)=\zeta^nf(\zeta^{-1})=0\). \qedend{$\square$}

%

\setcounter{theorem}{2}\begin{proposition}\label{r:3.3} \(h_f\) is irreducible over \(\mathbb Q\).

\end{proposition}

\emph{Proof.} Since \(f(1)=-1<0\) and \(f(t)\to\infty\), \(f\) has a root \(>1\), which is not a root of unity; so \(h_f\) is non-constant. By Gauss's lemma \(h_f=f/C_f\) is a monic polynomial in \(\mathbb Z[X]\). Suppose \(h_f=AB\) with \(A,B\) monic, integral (Gauss) and of positive degree. Write \(f=A\cdot(BC_f)\). By Lemma~\ref{r:3.1}, one of \(A\) and \(BC_f\) equals \(\pm\) its own reciprocal; call it \(D\). Then \(D\mid f\), \(D(0)\ne0\) and \(\widetilde D=\pm D\), so the roots of \(D\) are closed under \(\alpha\mapsto1/\alpha\). Every root \(\alpha\) of \(D\) therefore satisfies \(f(\alpha)=f(1/\alpha)=0\), hence \(f(\alpha)=\widetilde f(\alpha)=0\), and \(\alpha\) is a root of unity by Lemma~\ref{r:3.2}. If \(D=A\), this contradicts the fact that \(A\mid h_f\) has positive degree and no root of unity as a root. If \(D=BC_f\), pick a root \(\beta\) of \(B\); again \(\beta\) is a root of \(D\) that is not a root of unity, a contradiction. \qedend{$\square$}

%

\setcounter{theorem}{3}\begin{lemma}[{cyclotomic part, coprime case}]\label{r:3.4} If \(\gcd(a,b)=1\) and \(a>b\ge1\), then \(C_{P_{a,b}}\in\{1,\Phi_6\}\).

\end{lemma}

\emph{Proof.} Let \(F=P_{a,b}\) and let \(\zeta\) be a root of unity with \(F(\zeta)=0\). By Lemma~\ref{r:3.2}, \(u=\zeta^b\) is a primitive cube root of unity and \(\zeta^{a-b}=-u\). Since \(\gcd(b,a-b)=1\), there are integers \(s,t\) with \(sb+t(a-b)=1\), so \(\zeta=u^s(-u)^t\) and \(\zeta^6=1\).

\begin{itemize}
\tightlist
\item
  \(\zeta=1\) is impossible, since \(F(1)=-1\).
\item
  \(\zeta=-1\) is impossible, since \(F(-1)\) is odd.
\item
  If \(\zeta^3=1\), then \(-u=\zeta^{a-b}\) would have order dividing \(3\); but \(-u\) has order \(6\).
\end{itemize}

So \(\zeta\) is a primitive sixth root of unity. Both primitive sixth roots are conjugate, so \(\Phi_6\mid F\). The root is simple: \(F'(\zeta)=0\) would give \(a\zeta^{a-1}=b\zeta^{b-1}\), hence \(a=b\) on taking moduli. So \(\Phi_6\) is the only cyclotomic factor that can divide \(F\), and \(\Phi_6^2\nmid F\); hence \(C_F\in\{1,\Phi_6\}\). \qedend{$\square$}

\emph{Remark.} Substituting a primitive sixth root of unity shows that \(C_{P_{a,b}}=\Phi_6\) exactly when \((a,b)\equiv(1,2)\) or \((5,4)\pmod 6\), and \(C_{P_{a,b}}=1\) otherwise (coprime \(a>b\ge1\)).


\setcounter{theorem}{4}\begin{lemma}[{rotations of the real root}]\label{r:3.5} Let \(y>1\) satisfy \(P_{n,m}(y)=0\) and let \(|\xi|=1\) with \(P_{n,m}(\xi y)=0\). Then \(\xi^n=\xi^m=1\).

\end{lemma}

\emph{Proof.} \(y^n=|\xi^ny^n|=|1+\xi^my^m|\le1+y^m=y^n\). Equality in the triangle inequality for the nonzero terms \(1\) and \(\xi^my^m\) forces \(\xi^my^m>0\), so \(\xi^m=1\). Then \(\xi^ny^n=1+y^m=y^n\), so \(\xi^n=1\). \qedend{$\square$}

\setcounter{theorem}{5}\begin{remark}[{literature on the factorisation}]\label{r:3.6} Proposition~\ref{r:3.3} and Lemma~\ref{r:3.4} are the case \(\varepsilon=\varepsilon'=-1\) of Ljunggren's theorem \cite[Thm.~3]{Ljunggren1960}, see also Tverberg \cite{Tverberg1960}, in the form of Boyd--Martin--Thom \cite[Lemma~4.1]{BoydMartinThom2015}. As reported by Koley--Reddy \cite[Introduction]{KoleyReddy2019}, the quadratic factor printed in \cite[Thm.~3]{Ljunggren1960} has the wrong sign in some cases. For example, \(X^{50}-X^4-1\) is divisible by \(X^4-X^2+1\) and not by \(X^4+X^2+1\) (direct computation). 
 Our proofs do not use \cite{Ljunggren1960}.

\end{remark}

\subsection*{Proof of Lemma C}

\emph{The case \(m_1,m_2>0\).} Let \(x>1\) be a common root of \(f_i=P_{n_i,m_i}\), \(i=1,2\), with \((n_1,m_1)\ne(n_2,m_2)\) and \(m_i>0\). Put
\[d_i=\gcd(n_i,m_i),\quad a_i=n_i/d_i,\quad b_i=m_i/d_i,\quad F_i=P_{a_i,b_i},\quad G_i=h_{F_i}.\]
Let \(M\) be the minimal polynomial of \(x\) over \(\mathbb Q\). It is monic, and integral by Gauss's lemma.

\emph{Step 1.} Since \(x>1\), \(x\) is not a root of unity, so it is a root of \(h_{f_i}\). By Proposition~\ref{r:3.3}, \(h_{f_i}\) is irreducible, so \(h_{f_i}=M\).

\emph{Step 2.} \(f_i(X)=F_i(X^{d_i})=C_{F_i}(X^{d_i})\,G_i(X^{d_i})\). All roots of \(C_{F_i}(X^{d_i})\) are roots of unity. No root \(\beta\) of \(G_i(X^{d_i})\) is one, since otherwise \(\beta^{d_i}\) would be a root of \(G_i\) that is a root of unity. Each irreducible factor of \(C_{F_i}(X^{d_i})\) has a root of unity as a root, so it is a cyclotomic polynomial (the minimal polynomial of a root of unity). By unique factorisation \(h_{f_i}=G_i(X^{d_i})\), so
\[M(X)=G_1(X^{d_1})=G_2(X^{d_2}). \tag{3.4}\label{eq:3.4}\]

\emph{Step 3 (\(d_1=d_2\)).} By \eqref{eq:3.4}, every exponent occurring in \(M\) is divisible by \(d_1\) and by \(d_2\), hence by \(L=\operatorname{lcm}(d_1,d_2)\). With \(\xi=e^{2\pi i/L}\) this gives \(M(\xi X)=M(X)\) as polynomials. So \(\xi x\) is a root of \(M\), hence of \(f_1\) and \(f_2\). Lemma~\ref{r:3.5}, with \(y=x\) and \(P_{n,m}=f_i\), gives \(\xi^{n_i}=\xi^{m_i}=1\), so \(L\mid d_i\). Since \(d_i\mid L\), we get \(d_1=d_2=L=:d\).

\emph{Step 4.} Now \eqref{eq:3.4} and injectivity of \(H(X)\mapsto H(X^d)\) give \(G_1=G_2=:G\). By Lemma~\ref{r:3.4}, \(F_i\in\{G,\ \Phi_6G\}\). If \(F_1=F_2\), then \((a_1,b_1)=(a_2,b_2)\), and since \(d_1=d_2\) also \((n_1,m_1)=(n_2,m_2)\), which is excluded. So, after swapping indices if necessary,
\[F_2=\Phi_6F_1,\qquad F_1=P_{a,b},\quad F_2=P_{a+2,e}.\]

\emph{Step 5.} Expanding \((X^2-X+1)(X^a-X^b-1)=X^{a+2}-X^e-1\) and sorting by sign gives
\[X^{a}+X^{b+1}+X+X^{e}=X^{a+1}+X^{b+2}+X^{b}+X^{2}.\]
Both sides have non-negative coefficients, so the \textbf{multisets} of exponents agree:
\[\{a,\ b+1,\ 1,\ e\}=\{a+1,\ b+2,\ b,\ 2\}.\]
Since \(a\ge b+1\), the three numbers \(a,b+1,1\) are \(<a+1\), so \(e=a+1\). Removing one copy of \(a+1\) from each side leaves \(\{a,b+1,1\}=\{b+2,b,2\}\). The element \(1\) forces \(b=1\). Removing one copy each of \(1\) and \(2\) leaves \(\{a\}=\{3\}\). Hence \((a_1,b_1)=(3,1)\) and \((a_2,b_2)=(5,4)\).

\emph{Step 6.} \(\{(n_1,m_1),(n_2,m_2)\}=\{(3d,d),(5d,4d)\}\), and \(x^d>1\) is a root of \(F_1=X^3-X-1\). Its only root in \((1,\infty)\) is \(\rho\), so \(x=\rho^{1/d}\).

\emph{The case of a lower exponent \(0\).} \(P_{n,0}=X^n-2\) is irreducible by Eisenstein at \(2\), also for \(n=1\). If \(x^n=2\) and \(P_{n',m'}(x)=0\) with \(m'>0\), then \(X^n-2\), the minimal polynomial of \(x\), divides \(P_{n',m'}\) in \(\mathbb Q[X]\), hence in \(\mathbb Z[X]\) since \(X^n-2\) is monic, so \(-2\) divides \(P_{n',m'}(0)=-1\), which is impossible. If \(x^n=x^{n'}=2\), then \(n=n'\). So a pair with lower exponent \(0\) never shares the root \(x>1\) with a different pair.

\emph{Converse.} \(X^5-X^4-1=(X^2-X+1)(X^3-X-1)\), so \(\rho^{1/d}\) is a common root of \(P_{3d,d}\) and \(P_{5d,4d}\) for every \(d\ge1\). \qedend{$\blacksquare$}

\setcounter{theorem}{6}\begin{remark}\label{r:3.7} Lemma C is new as a statement, but it is a short consequence of Ljunggren's theorem. In the coprime case it can be derived from \cite[Lemma~4.1]{BoydMartinThom2015}: the two trinomials share their non-cyclotomic factor, and one compares the forms \(P\) and \(\Phi_6P\). As we read it, \cite[Lemma~4.1]{BoydMartinThom2015} also covers Steps 1--2 when \(\gcd(n,m)>1\); the additional input is Step 3 (\(d_1=d_2\)) and Step 5. 

\end{remark}

\section{\texorpdfstring{Three points and the structure of $T(x)$}{Three points and the structure of T(x)}}\label{sec:4}

%

\setcounter{theorem}{0}\begin{lemma}\label{r:4.1} For \(p,q\in\mathbb Z\): \(x^p+x^q\in\Gamma\) iff \(|p-q|\in D(x)\), and then \(x^p+x^q=x^{\min(p,q)+\nu(|p-q|)}\).

\end{lemma}

\emph{Proof.} Let \(\mu=\min(p,q)\), \(m=|p-q|\). Then \(x^p+x^q=x^\mu(1+x^m)\), which lies in \(\Gamma\) iff \(1+x^m=x^n\) for some \(n\in\mathbb Z\). Since \(x^n>x^m\), \(n>m\ge0\), so \((n,m)\in T(x)\). The converse is immediate. \qedend{$\square$}

%

\setcounter{theorem}{1}\begin{corollary}[{three-point reduction; triad criterion of \cite{CampolinaMailybaev2021}}]\label{r:4.2} Let \(a<b<c'\) with \(b-a=x^p\), \(c'-b=x^q\), \(c'-a=x^r\). Then exactly one of the following holds:

\begin{center}
\begin{tabular}{|l|l|l|}
\hline
Case & Relation & Element of \(T(x)\) \\ \hline
\(p=q\) & \(x^{r-p}=2\) & \((r-p,0)\) \\
\(p<q\) & \(x^{r-p}-x^{q-p}=1\) & \((r-p,\,q-p)\) \\
\(p>q\) & \(x^{r-q}-x^{p-q}=1\) & \((r-q,\,p-q)\) \\
\hline
\end{tabular}
\end{center}

Conversely, if \((n,m)\in T(x)\), then \(\{0,1,x^n\}\) is admissible, with distances \(1\), \(x^n-1=x^m\), \(x^n\). Hence
\[N(x)\ge3\iff T(x)\ne\emptyset. \tag{4.1}\label{eq:4.1}\]

\end{corollary}

%

\setcounter{theorem}{2}\begin{lemma}[{structure of $T(x)$}]\label{r:4.3} Exactly one of the following holds.

\begin{enumerate}
\def\labelenumi{\arabic{enumi}.}
\tightlist
\item
  \(T(x)=\emptyset\).
\item
  \(T(x)=\{(n,0)\}\), i.e.~\(x^n=2\).
\item
  \(T(x)=\{(n,m)\}\) with \(n>m>0\) and \(n\ne2m\).
\item
  \(T(x)=\{(2d,d)\}\) with \(d\ge1\). This holds iff \(x^d=\varphi\) for some \(d\ge1\).
\item
  \(T(x)=\{(3d,d),(5d,4d)\}\) with \(d\ge1\). This holds iff \(x^d=\rho\) for some \(d\ge1\).
\end{enumerate}

\end{lemma}

\emph{Proof.} (a) Two elements \((n,0),(n',0)\) give \(x^n=x^{n'}=2\), so \(n=n'\). (b) An element \((n,0)\) excludes every element with \(m'>0\) (Lemma C, case of lower exponent \(0\)). (c) Two distinct elements \(A,B\) with \(m>0\) give, by Lemma C, \(x^d=\rho\) and \(\{A,B\}=\{(3d,d),(5d,4d)\}\); \(d\) is determined by \(x\), since \(d\mapsto x^d\) is strictly increasing. A third element \(C\) would have \(m>0\) by (b), and Lemma C applied to \(A,C\) gives \(C=B\). (d) Hence \(|T(x)|\le2\), with equality only as in item 5. Conversely, \(x^d=\rho\) gives both relations via \(X^5-X^4-1=\Phi_6\cdot(X^3-X-1)\), and \((3d,d)\in T(x)\) forces \(x^d=\rho\). Likewise \((5d,4d)\in T(x)\) forces \(x^d=\rho\), since the only root of \(X^5-X^4-1=\Phi_6\cdot(X^3-X-1)\) in \((1,\infty)\) is \(\rho\). (e) If \((2m,m)\in T(x)\) with \(m>0\), then \(x^m>0\) is a root of \(X^2-X-1\), so \(x^m=\varphi\); conversely \(x^d=\varphi\) gives \((2d,d)\in T(x)\). (f) If \(x^d=\varphi\), a further element would have \(m>0\) by (b), and (c) would give \((2d,d)\in\{(3e,e),(5e,4e)\}\), i.e. \(2d=3e,\ d=e\) or \(2d=5e,\ d=4e\); both are impossible. Exhaustiveness and exclusiveness follow from \(|T(x)|\) and the conditions on \((n,m)\). \qedend{$\square$}

In particular the families \(x^d=\varphi\) and \(x^d=\rho\) are disjoint, and \(x^n=2\) lies in neither.

%

\setcounter{theorem}{3}\begin{proposition}[{$T(\rho)$ and $T(\varphi)$ without Lemma C}]\label{r:4.4} \(T(\rho)=\{(3,1),(5,4)\}\) and \(T(\varphi)=\{(2,1)\}\).

\end{proposition}

\emph{Proof.} Let \(q\in\{\rho,\varphi\}\), \((n,m)\in T(q)\) and \(k=n-m\ge1\), so \(q^m(q^k-1)=1\). If \(k\ge3\), then \(q^k-1\ge q^3-1>1\) (as \(\rho^3=\rho+1>2\) and \(\varphi^3=2\varphi+1>2\)), so \(q^m(q^k-1)>1\); impossible. For \(k=1,2\) use \(\rho-1=\rho^{-4}\), \(\rho^2-1=\rho^{-1}\), \(\varphi-1=\varphi^{-1}\), \(\varphi^2-1=\varphi\): we get \(\rho^{m-4}=1\) or \(\rho^{m-1}=1\), i.e. \((n,m)\in\{(5,4),(3,1)\}\); and \(\varphi^{m-1}=1\) or \(\varphi^{m+1}=1\), where only \(m=1\), \((n,m)=(2,1)\) is possible. \qedend{$\square$}

(Campolina--Mailybaev list the corresponding triads \cite[Table~1(c)]{CampolinaMailybaev2021}.)

\section{Four points}\label{sec:5}

%

\setcounter{theorem}{0}\begin{proposition}\label{r:5.1} A four-point set with step sequence \((\delta_1,\delta_2)\) is admissible iff
\[m_1:=|\delta_1|\in D(x),\qquad m_2:=|\delta_2|\in D(x),\qquad m_3:=|\tau(-\delta_1)-\delta_2|\in D(x).\]
Equivalently, with these \(m_i\) and \(n_i=\nu(m_i)\), the three relations \((n_i,m_i)\) lie in \(T(x)\); they need not be distinct.

\end{proposition}

\emph{Proof.} After scaling, the gaps are \(x^{-\delta_1},1,x^{\delta_2}\). By (G1) and Lemma~\ref{r:4.1}: \(x^{-\delta_1}+1\in\Gamma\) iff \(|\delta_1|\in D(x)\), and then the sum is \(x^{\tau(-\delta_1)}\); \(1+x^{\delta_2}\in\Gamma\) iff \(|\delta_2|\in D(x)\); and, given the first condition, the total \(x^{\tau(-\delta_1)}+x^{\delta_2}\) lies in \(\Gamma\) iff \(m_3\in D(x)\). The value \(m_3\) is defined only once \(m_1\in D(x)\), so the conditions are read in this order. These cover all six distances. \qedend{$\square$}

%

\setcounter{theorem}{1}\begin{proposition}[{one relation}]\label{r:5.2} Suppose \(T(x)=\{(n,m)\}\).

\begin{enumerate}
\def\labelenumi{(\roman{enumi})}
\tightlist
\item
  If \(m=0\), then \(N(x)=3\).
\item
  If \(m>0\) and \(n\ne2m\), then \(N(x)=3\).
\item
  If \(m>0\) and \(n=2m\), then the only step sequence of an admissible four-point set is \((-m,m)\), and \(N(x)=4\).
\end{enumerate}

\end{proposition}

\emph{Proof.} \(N(x)\ge3\) by \eqref{eq:4.1}.

\emph{Case \(m=0\).} The only candidate is \((\delta_1,\delta_2)=(0,0)\); then \(\tau(0)=n\) and \(m_3=n\notin D(x)=\{0\}\). So \(N(x)\le3\).

\emph{Case \(m>0\).} Now \(D(x)=\{m\}\), \(\tau(m)=n\), \(\tau(-m)=n-m\), and

\begin{center}
\begin{tabular}{|l|l|l|l|l|l|}
\hline
Pattern & \((\delta_1,\delta_2)\) & Gaps & \(\tau(-\delta_1)\) & \(m_3\) & \(m_3=m\)? \\ \hline
P1 & \((m,m)\) & \(x^{-m},1,x^{m}\) & \(n-m\) & \(\lvert n-2m\rvert\) & see below \\
P2 & \((m,-m)\) & \(x^{-m},1,x^{-m}\) & \(n-m\) & \(n\) & no, \(n>m\) \\
P3 & \((-m,m)\) & \(x^{m},1,x^{m}\) & \(n\) & \(n-m\) & iff \(n=2m\) \\
P4 & \((-m,-m)\) & \(x^{m},1,x^{-m}\) & \(n\) & \(n+m\) & no \\
\hline
\end{tabular}
\end{center}

For P1, \(|n-2m|=m\) means \(n=m\) (excluded) or \(n=3m\). In the latter case \(x^m=\rho\), which is item 5 of Lemma~\ref{r:4.3} and contradicts \(|T(x)|=1\). So only P3 with \(n=2m\) survives; this proves (ii) and the first half of (iii). For (iii), P3 is admissible, so \(N(x)\ge4\). A five-point set would have \((\delta_1,\delta_2)=(\delta_2,\delta_3)=(-m,m)\) by (G4), forcing \(\delta_2=m=-m\), which is impossible. \qedend{$\square$}

\setcounter{theorem}{2}\begin{corollary}\label{r:5.3} If \(N(x)\ge4\), then \(x^d=\varphi\) or \(x^d=\rho\) for some \(d\ge1\).

\end{corollary}

\emph{Proof.} By Lemma~\ref{r:4.3} and Proposition~\ref{r:5.2}, items 1--3 of Lemma~\ref{r:4.3} give \(N(x)\le3\). \qedend{$\square$}

\setcounter{theorem}{3}\begin{remark}[{one relation can give four points}]\label{r:5.4} A relation constrains only \(|\delta|\), so it can be used in both orders of the two gaps and at any scale. In \(E_\varphi=\{0,1,\varphi,\varphi^2\}\) the distances are \(\varphi^{-1},1,1,\varphi,\varphi,\varphi^2\). All four triples are instances of the single identity \(1+\varphi=\varphi^2\):

\begin{center}
\begin{tabular}{|l|l|l|}
\hline
Triple & Gaps & Identity \\ \hline
\(0,1,\varphi\) & \(1,\varphi^{-1}\) & \(1+\varphi^{-1}=\varphi\) \\
\(1,\varphi,\varphi^2\) & \(\varphi^{-1},1\) & \(\varphi^{-1}+1=\varphi\) \\
\(0,1,\varphi^2\) & \(1,\varphi\) & \(1+\varphi=\varphi^2\) \\
\(0,\varphi,\varphi^2\) & \(\varphi,1\) & \(\varphi+1=\varphi^2\) \\
\hline
\end{tabular}
\end{center}

\end{remark}

\section{Coset reduction}\label{sec:6}

%

\setcounter{theorem}{0}\begin{lemma}\label{r:6.1} Suppose \(T(x)\ne\emptyset\) and \(g\ge1\) divides both entries of every \((n,m)\in T(x)\). If \(S\) is \((x,c)\)-admissible, there is \(i\in\mathbb Z\) such that all distances of \(S\) lie in \(c\,x^i(x^g)^{\mathbb Z}\), i.e.~\(S\) is \((x^g,cx^i)\)-admissible.

\end{lemma}

\emph{Proof.} Write \(|s-t|=c\,x^{e(s,t)}\). It suffices to show that \(e\bmod g\) is constant; for \(|S|\le2\) this is trivial. \emph{Triples:} for \(a<b<c'\) in \(S\) with exponents \(p,q,r\) of \(b-a\), \(c'-b\), \(c'-a\), Corollary~\ref{r:4.2} gives \((r-\min(p,q),|p-q|)\in T(x)\). So \(g\mid p-q\) and \(g\mid r-\min(p,q)\), i.e.~\(p\equiv q\equiv r\pmod g\). \emph{Pairs sharing a point} form a triple. \emph{Disjoint pairs} \(\{s,t\},\{s',t'\}\) are linked through \(\{t,s'\}\). \qedend{$\square$}

(The same argument with exponent classes modulo \(g\) is used in Lemma~\ref{r:10.3}.)

\setcounter{theorem}{1}\begin{corollary}\label{r:6.2} Under the hypotheses of Lemma~\ref{r:6.1}, \(N(x)=N(x^g)\).

\end{corollary}

\emph{Proof.} Lemma~\ref{r:6.1} and the independence of \(N\) from the scale give \(N(x)\le N(x^g)\); the inclusion \((x^g)^{\mathbb Z}\subset x^{\mathbb Z}\) gives the reverse. \qedend{$\square$}

\textbf{The two families.} If \(x^d=\rho\), take \(g=d\): \(T(x)=\{(3d,d),(5d,4d)\}\) and \(x^g=\rho\). Lemma~\ref{r:4.3} is needed here: the hypothesis of Lemma~\ref{r:6.1} concerns all of \(T(x)\). Lemma~\ref{r:6.1} is used only for \(x^d=\rho\) (the plastic case of Theorem~A and item~5 in the proof of Theorem~B). For \(x^d=\varphi\) it is not needed: \(T(x)=\{(2d,d)\}\), and Proposition~\ref{r:5.2}(iii) applies directly for every \(d\ge1\).

\section{The plastic case}\label{sec:7}

%

\setcounter{theorem}{0}\begin{proposition}\label{r:7.1} \(N(\rho)=5\), and the five-point step sequences for \(\rho\) are exactly \((-4,1,1)\) and \((-1,-1,4)\).

\end{proposition}

\emph{(The value \(N(\rho)=5\) is \cite[Thm.~4.1.1]{LeutbecherMartinet1982}, see Remark~\ref{r:9.5} for the status of its proof after \cite{Martinet2013erratum}; the list of step sequences is used for Theorem B.)}

\emph{Proof.} By Proposition~\ref{r:4.4}, \(D(\rho)=\{1,4\}\) with \(\nu(1)=3\), \(\nu(4)=5\). So
\[\tau(1)=3,\quad \tau(-1)=2,\quad \tau(4)=5,\quad \tau(-4)=1,\]
that is, \(1+\rho=\rho^3\), \(1+\rho^{-1}=\rho^2\), \(1+\rho^4=\rho^5\), \(1+\rho^{-4}=\rho\).

\emph{Four points.} By Proposition~\ref{r:5.1}, \(\delta_1,\delta_2\in\{\pm1,\pm4\}\), and the pattern is admissible iff \(m_3=|\tau(-\delta_1)-\delta_2|\in\{1,4\}\).

\begin{center}
\begin{tabular}{|r|r|l|l|l|l|}
\hline
\(\delta_1\) & \(\tau(-\delta_1)\) & \(\delta_2=-1\) & \(\delta_2=1\) & \(\delta_2=-4\) & \(\delta_2=4\) \\ \hline
\(-1\) & \(3\) & \(m_3=4\) \(\checkmark\) & \(2\) & \(7\) & \(1\) \(\checkmark\) \\
\(1\) & \(2\) & \(3\) & \(1\) \(\checkmark\) & \(6\) & \(2\) \\
\(-4\) & \(5\) & \(6\) & \(4\) \(\checkmark\) & \(9\) & \(1\) \(\checkmark\) \\
\(4\) & \(1\) & \(2\) & \(0\) & \(5\) & \(3\) \\
\hline
\end{tabular}
\end{center}

(The entry \(m_3=0\) fails because \(0\notin D(\rho)\).) So the admissible pairs are exactly
\[(-1,-1),\quad(-1,4),\quad(1,1),\quad(-4,1),\quad(-4,4). \tag{7.1}\label{eq:7.1}\]
Successors: \(-4\to\{1,4\}\), \(-1\to\{-1,4\}\), \(1\to\{1\}\), \(4\to\emptyset\).

\emph{Five points.} By (G4), both consecutive pairs of a five-point step sequence lie in \eqref{eq:7.1}. So the candidates are \((1,1,1)\), \((-1,-1,-1)\), \((-1,-1,4)\), \((-4,1,1)\).

\begin{center}
\begin{tabular}{|l|l|>{\raggedright\arraybackslash}p{0.33\textwidth}|l|}
\hline
Steps & Gap exponents & Running sums & Result \\ \hline
\((1,1,1)\) & \(0,1,2,3\) & \(1+\rho=\rho^3\); \(\rho^3+\rho^2=\rho^5\); \(\rho^5+\rho^3\): \(m=2\notin D\) & no \\
\((-1,-1,-1)\) & \(0,-1,-2,-3\) & \(1+\rho^{-1}=\rho^2\); \(\rho^2+\rho^{-2}=\rho^3\); \(\rho^3+\rho^{-3}\): \(m=6\notin D\) & no \\
\((-4,1,1)\) & \(0,-4,-3,-2\) & \(\rho\); \(\rho^2\); \(\rho^3\) & see below \\
\((-1,-1,4)\) & \(0,-1,-2,2\) & \(\rho^2\); \(\rho^3\); \(\rho^5\) & see below \\
\hline
\end{tabular}
\end{center}

The running sums are the windows starting at the first gap. Windows of length \(\le3\) are covered by \eqref{eq:7.1} via (G4); only the total sum is new.

The last two rows are \(E_\rho=\{0,1,\rho,\rho^2,\rho^3\}\) and \(E'_\rho=\{0,1,\rho^2,\rho^3,\rho^5\}\). All ten distances of \(E_\rho\) are powers of \(\rho\):

\begin{center}
\begin{tabular}{|l|l|l|l|l|}
\hline
 & \(0\) & \(1\) & \(\rho\) & \(\rho^2\) \\ \hline
\(1\) & \(1\) &  &  &  \\
\(\rho\) & \(\rho\) & \(\rho^{-4}\) &  &  \\
\(\rho^2\) & \(\rho^2\) & \(\rho^{-1}\) & \(\rho^{-3}\) &  \\
\(\rho^3\) & \(\rho^3\) & \(\rho\) & \(1\) & \(\rho^{-2}\) \\
\hline
\end{tabular}
\end{center}

These follow from \(\rho^3-\rho=1\) (giving \(\rho^2-1=\rho^{-1}\), \(\rho^3-1=\rho\)) and \(\rho^5-\rho^4=1\) (giving \(\rho-1=\rho^{-4}\), \(\rho^2-\rho=\rho^{-3}\), \(\rho^3-\rho^2=\rho^{-2}\)). Moreover
\[\rho^5-\rho^2E_\rho=\{\rho^5,\rho^3,\rho^2,1,0\}=E'_\rho,\]
using \(\rho^5-\rho^2=\rho^3\), \(\rho^5-\rho^3=\rho^2\), \(\rho^5-\rho^4=1\). So \(E'_\rho\) is admissible as well.

\emph{Six points.} A six-point step sequence would have \((\delta_2,\delta_3)\in\{(1,1),(-1,4)\}\) (tail of a five-point sequence) and \((\delta_2,\delta_3)\in\{(-4,1),(-1,-1)\}\) (head). These sets are disjoint, so \(N(\rho)=5\). \qedend{$\square$}

The set \(F_\rho=\{0,\rho^2,\rho^4,\rho^5,\rho^7\}\) equals \(\rho^2E'_\rho=\rho^7-\rho^4E_\rho\), so it is in the same class; it is the representative used in the computations of Section~\ref{sec:11}.

\section{Proofs of Theorems A and B}\label{sec:8}

\emph{Proof of Theorem A.} By Lemma~\ref{r:4.3}:

\begin{center}
\begin{tabular}{|l|l|l|>{\raggedright\arraybackslash}p{0.3\textwidth}|}
\hline
\shortstack[l]{Case of\\Lemma~\ref{r:4.3}} & \(T(x)\) & \(N(x)\) & Reason \\ \hline
1 & \(\emptyset\) & \(2\) & \eqref{eq:4.1} \\
2 & \(\{(n,0)\}\) & \(3\) & Prop.~\ref{r:5.2}(i) \\
3 & \(\{(n,m)\}\), \(m>0\), \(n\ne2m\) & \(3\) & Prop.~\ref{r:5.2}(ii) \\
4 & \(\{(2d,d)\}\) & \(4\) & Prop.~\ref{r:5.2}(iii) \\
5 & \(\{(3d,d),(5d,4d)\}\) & \(5\) & Cor.~\ref{r:6.2} with \(g=d\), and Prop.~\ref{r:7.1} \\
\hline
\end{tabular}
\end{center}

The cases of Lemma~\ref{r:4.3} are exhaustive and mutually exclusive. Case~5 gives the plastic case of Theorem~A, \(x^d=\rho\), and case~4 gives the family \(x^d=\varphi\). Cases~2--3 cover \(T(x)\ne\emptyset\) outside both families, and case~1 is \(T(x)=\emptyset\). \qedend{$\blacksquare$}

\emph{Proof of Theorem B.} All distances of \(E\) are powers of \(x\): by Corollary~\ref{r:4.2} if \(T(x)=\{(n,m)\}\); by Remark~\ref{r:5.4} and Section~\ref{sec:7} for the two families, since powers of \(\varphi=x^d\) or \(\rho=x^d\) are powers of \(x\); trivially for \(\{0,1\}\). As \(|E|=N(x)\) (Theorem A), every \(b+\varepsilon x^jcE\) is extremal.

Conversely let \(S\) be extremal; we may take \(c=1\).

\begin{itemize}
\tightlist
\item
  \emph{Item 1.} \(S=\{s,s+x^j\}=s+x^jE\).
\item
  \emph{Item 2.} By Lemma~\ref{r:4.1}, \(|\delta_1|\in D(x)\), and \(D(x)=\{0\}\) (Lemma~\ref{r:4.3}); so the only step sequence is \((0)\), so \(S=s_0+x^e\{0,1,2\}=s_0+x^eE\), as \(x^n=2\).
\item
  \emph{Item 3.} By Lemma~\ref{r:4.1}, \(|\delta_1|\in D(x)=\{m\}\) (Lemma~\ref{r:4.3}), so the step sequence is \((m)\) or \((-m)\). In the first case (gaps \(x^e,x^{e+m}\)) \(S=s_0+x^e\{0,1,1+x^m\}=s_0+x^eE\). In the second (gaps \(x^{e+m},x^e\)) \(S=s_0+x^e\{0,x^m,x^n\}=(s_0+x^{e+n})-x^eE\), since \(x^n-\{0,1,x^n\}=\{x^n,x^m,0\}\).
\item
  \emph{Item 4.} Let \(x^d=\varphi\), \(d\ge1\). By Lemma~\ref{r:4.3}, \(T(x)=\{(2d,d)\}\), so by Proposition~\ref{r:5.2}(iii) with \(m=d\) the step sequence is \((-d,d)\). The gaps are \(x^{e+d},x^e,x^{e+d}\), and
  \[S=s_0+x^e\{0,\ x^d,\ x^d+1,\ 2x^d+1\}=s_0+x^e\{0,\varphi,\varphi^2,\varphi^3\}=s_0+x^{e+d}E_\varphi,\]
  using \(\varphi+1=\varphi^2\) and \(2\varphi+1=\varphi^3\). This holds uniformly in \(d\ge1\) (the case \(x=\varphi\) is \(d=1\)), with \(\varepsilon=+1\); Lemma~\ref{r:6.1} is not needed.
\item
  \emph{Item 5.} For \(x=\rho\), by Proposition~\ref{r:7.1} and (G2), \(S\) is the image of \(E_\rho\) or \(E'_\rho\) under some \(t\mapsto b+\rho^jt\). Since \(E'_\rho=\rho^5-\rho^2E_\rho\), \(S=b+\varepsilon\rho^jE_\rho\). For \(x^d=\rho\) with \(d\ge2\), Lemma~\ref{r:6.1} applies with \(g=d\), since \(d\) divides every entry of \(T(x)=\{(3d,d),(5d,4d)\}\): there is \(i\in\mathbb Z\) such that \(S/x^i\) is \((\rho,1)\)-admissible. It has \(N(x)=5=N(\rho)\) points, so it is extremal for \(\rho\), and by the case \(x=\rho\), \(S/x^i=b'+\varepsilon\rho^{j'}E_\rho\). Hence \(S=x^ib'+\varepsilon x^{dj'+i}E_\rho\). \qedend{$\blacksquare$}
\end{itemize}

%

\setcounter{theorem}{0}\begin{remark}[{the sign}]\label{r:8.1} The sign \(\varepsilon=-1\) is needed when \(x^d=\rho\), and when \(T(x)=\{(n,m)\}\) with \(m>0\) outside both families. In powers of \(x\), \(E_\rho\) and its reflection have step sequences \((-4d,d,d)\) and \((-d,-d,4d)\); the three-point sets have \((m)\) and \((-m)\). These differ, so by (G2) no map \(t\mapsto b+x^jt\) joins them. In the remaining cases \(E\) is its own reflection up to translation: \(\varphi^2-E_\varphi=E_\varphi\), \(2-\{0,1,2\}=\{0,1,2\}\), \(1-\{0,1\}=\{0,1\}\).

\end{remark}

%

\setcounter{theorem}{1}\begin{remark}\label{r:8.2} For \(x=\rho\) every admissible four-point set lies in an extremal set. The same holds for every \(x\) with \(x^d=\rho\) (by Lemma~\ref{r:6.1} all steps lie in \(d\cdot\{\pm1,\pm4\}\) and the argument below scales by \(d\)). Four of the pairs \eqref{eq:7.1} are windows of the two five-point sequences. The fifth, \((-4,4)\), is the step sequence of \(\{0,1,\rho,\rho^3\}\subset E_\rho\), with gaps \(1,\rho^{-4},1\). By (G2) the corresponding five-point superset can be moved along with the four-point set.

\end{remark}

\section{Relation to Lenstra's constant}\label{sec:9}

For a number field \(K\) and a subgroup \(\Gamma\le\mathcal O_K^\times\), let \(M(K,\Gamma)\) be the largest \(m\) such that there are \(\omega_1,\dots,\omega_m\in\mathcal O_K\) with \(\omega_i-\omega_j\in\Gamma\) for all \(i\ne j\). Then \(M(K,\mathcal O_K^\times)=M(K)\) is Lenstra's constant \cites{Lenstra1977}[\S1]{LeutbecherMartinet1982}.

%

\setcounter{theorem}{0}\begin{proposition}\label{r:9.1} Let \(x>1\) be real with \(N(x)\ge3\) and \(x^d\ne2\) for every integer \(d\ge1\) (equivalently, \(T(x)\) contains a pair \((n,m)\) with \(m>0\)). Then \(x\) is a unit of \(K=\mathbb Q(x)\), and \(N(x)=M(K,\pm x^{\mathbb Z})\le M(K)\).

\end{proposition}

\emph{Proof.} By \eqref{eq:4.1} and the hypothesis, \(x^n-x^m=1\) for some \(n>m>0\). So \(x\) is a root of the monic \(X^n-X^m-1\), whose constant term is \(-1\), and \(x\) is a unit. Let \(S=\{s_0<\dots<s_k\}\) be \((x,1)\)-admissible, and replace \(S\) by \((S-s_0)/(s_1-s_0)\), an image under a map of \(\mathcal A_x\). Then \(S\) contains \(0\), every point is a sum of powers of \(x\) with integer exponents, so \(S\subset\mathbb Z[x,x^{-1}]=\mathbb Z[x]\subset\mathcal O_K\), and all differences lie in \(\pm x^{\mathbb Z}\). Conversely, a sequence in \(\mathcal O_K\) with all differences in \(\pm x^{\mathbb Z}\) is, in the real embedding containing \(x\), an admissible set. \qedend{$\square$}

The hypothesis \(x^d\ne2\) cannot be dropped. For \(m=0\) the relation is \(X^n-2\), whose constant term is \(-2\), so \(x=2^{1/n}\) is not a unit and \(\mathbb Z[x,x^{-1}]=\mathbb Z[x,\tfrac12]\not\subset\mathcal O_K\); for instance \(N(2)=3\) (the set \(\{0,1,2\}\)) while \(M(\mathbb Q)=2\). By Lemma~\ref{r:4.3}, the cases \(m=0\) and \(m>0\) cannot occur for the same \(x\), so for \(N(x)\ge3\) exactly one of them holds.

%

\setcounter{theorem}{1}\begin{corollary}[{\cite{LeutbecherMartinet1982}}]\label{r:9.2} \(N(\varphi)\le M(\mathbb Q(\sqrt5))=4\) and \(N(\rho)\le M(\mathbb Q(\rho))=5\), with equality.

\end{corollary}

Equality holds because of the explicit sets \(E_\varphi\), \(E_\rho\). Only the inclusion \(\pm q^{\mathbb Z}\subseteq\mathcal O_K^\times\) is used, not the full unit group. For the record, the unit groups are as large as they can be:

%

\setcounter{theorem}{2}\begin{remark}[{unit groups}]\label{r:9.3} \(\mathcal O_{\mathbb Q(\sqrt5)}^\times=\pm\varphi^{\mathbb Z}\) and \(\mathcal O_{\mathbb Q(\rho)}^\times=\pm\rho^{\mathbb Z}\); also \(\mathcal O_K=\mathbb Z[q]\) in both cases, since the discriminants \(5\) and \(-23\) of \(X^2-X-1\) and \(X^3-X-1\) are squarefree. Both facts are recorded in the LMFDB \cite[2.2.5.1, regulator $0.48121\ldots=\log\varphi$;~3.1.23.1, regulator $0.28119\ldots=\log\rho$, torsion $\{\pm1\}$]{LMFDB}. A direct argument:

\begin{itemize}
\tightlist
\item
  In \(\mathbb Q(\sqrt5)\) a unit \(\eta>1\) has \(\eta+\eta'=t\in\mathbb Z\) and \(\eta\eta'=\pm1\) with \(|\eta'|<1\). If \(\eta\eta'=-1\), then \(t\ge1\) and \(\eta=(t+\sqrt{t^2+4})/2\ge\varphi\). If \(\eta\eta'=1\), then \(t=\eta+\eta^{-1}>2\), so \(t\ge3\) and \(\eta\ge\varphi^2\). So \(\varphi\) is the smallest unit \(>1\).
\item
  \(K=\mathbb Q(\rho)\) has signature \((1,1)\), so \(\mathcal O_K^\times=\pm\varepsilon^{\mathbb Z}\) with \(\varepsilon>1\). If \(\rho=\varepsilon^k\) with \(k\ge2\), then \(\varepsilon\) is irrational of degree \(3\), and its complex conjugates have modulus \(\varepsilon^{-1/2}<1\), so \(\varepsilon\) is a Pisot number smaller than \(\rho\). This contradicts Siegel's theorem that \(\rho\) is the smallest Pisot number \cite{Siegel1944}.
\end{itemize}

\end{remark}

%

\setcounter{theorem}{3}\begin{corollary}[five-term exceptional sequences in $\mathbb Q(\rho)$]\label{r:9.4} Let \(K=\mathbb Q(\rho)\). If \(\omega_1,\dots,\omega_5\in\mathcal O_K\) have all differences \(\omega_i-\omega_j\) (\(i\ne j\)) in \(\mathcal O_K^\times\), then \(\{\omega_1,\dots,\omega_5\}=b\pm\rho^jE_\rho\) for some \(b\in\mathbb Z[\rho]\) and \(j\in\mathbb Z\). Likewise, every four-term sequence in \(\mathcal O_{\mathbb Q(\sqrt5)}\) with unit differences is \(b\pm\varphi^jE_\varphi\) with \(b\in\mathbb Z[\varphi]\) (cf. \cite{Przybylski2026GQ}).
\end{corollary}

\emph{Proof.} By Remark~\ref{r:9.3}, \(\mathcal O_K^\times=\pm\rho^{\mathbb Z}\) and \(\mathcal O_K=\mathbb Z[\rho]\). In the real embedding the set is \((\rho,1)\)-admissible with \(5=N(\rho)\) points, so by Theorem B it equals \(b+\varepsilon\rho^jE_\rho\) with \(b\in\mathbb R\); since \(0\in E_\rho\), \(b\) is one of the \(\omega_i\), so \(b\in\mathbb Z[\rho]\). The case of \(\mathbb Q(\sqrt5)\) is identical, using the embedding with \(\varphi>1\) and \(N(\varphi)=4\). \qedend{$\square$}

The equivalence of \cite[Def.~2.3.2]{LeutbecherMartinet1982} also allows non-affine moves (e.g. \(t\mapsto1/t\) on normalised sequences), so it is coarser than the affine maps above; the class of \(E_\rho\) under it is closed under these moves.

\setcounter{theorem}{4}\begin{remark}[{Martinet's erratum}]\label{r:9.5} Martinet \cite{Martinet2013erratum} found that \cite[Prop.~4.1.2]{LeutbecherMartinet1982} is false. He also notes that, as a result, the proof of Theorem 4.1.1 for cubic fields is no longer complete, but that the method of \cite{LeutbecherMartinet1982} for degrees \(4\) and \(5\) still gives \(M(K)\le5\) for every cubic field. In 2013 he restored the totally real cubic case. So \(M(\mathbb Q(\rho))=5\), and with it Corollary~\ref{r:9.2}, still stands. Our proof of \(N(\rho)=5\) (Proposition~\ref{r:7.1}) is independent of \cite{LeutbecherMartinet1982}. A one-line upper bound is also available from the classical residue-field argument%
: the points of a normalised admissible set are pairwise incongruent modulo every prime ideal \(\mathfrak p\), because their differences are units. So \(|S|\le N\mathfrak p\). In \(\mathbb Z[\varphi]\) the prime \(2\) is inert (\(X^2+X+1\) is irreducible over \(\mathbb F_2\)), giving \(|S|\le4\). In \(\mathbb Z[\rho]\) the ideal \((5,\rho-2)\) has norm \(5\) (\(2^3-2-1\equiv0\bmod5\)), giving \(|S|\le5\).

\end{remark}

\setcounter{theorem}{5}\begin{remark}[{$d\ge2$}]\label{r:9.6} For \(x=\rho^{1/d}\) or \(\varphi^{1/d}\) with \(d\ge2\), the field \(\mathbb Q(x)\) can be larger than \(\mathbb Q(\rho)\) or \(\mathbb Q(\varphi)\), and \(M(\mathbb Q(x))\) may exceed \(5\). We do not identify \(M(\mathbb Q(x))\) with \(M(\mathbb Q(x^d))\). The constancy \(N(\rho^{1/d})=5\) comes from Lemma~\ref{r:6.1} (Corollary~\ref{r:6.2}) and \(N(\varphi^{1/d})=4\) from Proposition~\ref{r:5.2}(iii), not from Lenstra's constant.

\end{remark}

\section{Resolution of Campolina–Mailybaev's Remark 2}\label{sec:10}

Campolina and Mailybaev \cite[\S2]{CampolinaMailybaev2021} consider the \emph{logarithmic lattice} \(\Lambda=\{\pm\lambda^n:\ n\in\mathbb Z\}\), \(\lambda>1\). Three points \(k,p,q\in\Lambda\) form a \emph{triad} if \(k=p+q\), and \(\Lambda\) is \emph{non-degenerate} if every two nodes interact through a finite sequence of triads. Their Theorem 1 classifies non-degenerate lattices with \(\lambda\ge1.05\), and the bound \(a,b\le62\) appears in case (iii). Their Remark 2 conjectures that the theorem holds for every \(\lambda>1\), with no bound on \(a,b\).

\setcounter{theorem}{0}\begin{theorem}[{Remark 2 of \cite{CampolinaMailybaev2021} holds}]\label{r:10.1} For every \(\lambda>1\), the lattice \(\Lambda\) is non-degenerate iff one of the following holds:

\begin{enumerate}
\def\labelenumi{\arabic{enumi}.}
\tightlist
\item
  \(\lambda=2\); the triads at unity are those of \((b,a)=(1,0)\) \cite[Table~1(a)]{CampolinaMailybaev2021};
\item
  \(\lambda=\rho\) (the plastic number \(\sigma\) of \cite{CampolinaMailybaev2021}); the twelve triads at unity are those of \((3,1)\) and \((5,4)\) \cite[Table~1(c)]{CampolinaMailybaev2021};
\item
  \(\lambda^b-\lambda^a=1\) for coprime integers \(1\le a<b\) with \((a,b)\notin\{(1,3),(4,5)\}\), with \textbf{no upper bound} on \(a,b\); the six triads at unity are those of this single relation \cite[Table~1(b)]{CampolinaMailybaev2021}.
(In \cite[Thm.~1(iii)]{CampolinaMailybaev2021} the bound \(a,b\le62\) is only a necessary condition: of the \(1191\) coprime pairs \(1\le a<b\le62\), exactly \(199\) have \(\lambda\ge1.05\), including \((1,3)\) and \((4,5)\).)
\end{enumerate}

\end{theorem}

The proof is given at the end of this section, after two lemmas.

\textbf{How their proof uses the bounds.} We checked the arXiv version \cite[arXiv:2005.14027v1]{CampolinaMailybaev2021} (the only arXiv version): Table~1 on p.~4, Theorem~1--Lemma~3 on pp.~5--6, Theorem~6 and Corollary~7 on p.~9. Statement and page numbers in this section refer to that version. 
 In the proof of Theorem~1, the restriction \(\lambda\ge1.05\) and the bound \(62\) enter \textbf{only through Lemma~3}. The degenerate case with a common divisor uses "case (b) of Lemma~3", and the classification is "a direct consequence of Lemma~3". The number \(62\) comes from the proof of Lemma~3: \(p_{62,63}(1.05)>0\) gives \(\lambda(a,b)<1.05\) whenever \(b\ge63\). Four further steps of the proof are used without being stated as lemmas: the sign analysis of triads, the connectivity of the lattice, the separation of exponent classes modulo \(g\), and the claim that all triads are those of Table 1(b), i.e. the "only if" direction of Lemma~3. We make the first three explicit below as Lemmas 10.2 and 10.3; the fourth is covered by Lemma C through Lemma~\ref{r:4.3}.

In their notation, \(p_{a,b}(\lambda)=\lambda^b-\lambda^a-1\) with \(0\le a<b\), i.e.~\((b,a)\in T(\lambda)\).

\textbf{Formalisation.} Let \(G_\lambda\) be the graph on \(\Lambda\) in which the three nodes of each triad are pairwise adjacent. We read "non-degenerate" in \cite{CampolinaMailybaev2021} as: \(G_\lambda\) is connected. Joining only \(k\) to \(p\) and \(k\) to \(q\) gives the same connectivity, since \(p\) and \(q\) are then joined by the path \(p-k-q\).

%

\setcounter{theorem}{1}\begin{lemma}[{triad sign analysis; implicit in \cite[(4) and Table~1]{CampolinaMailybaev2021}}]\label{r:10.2} The triads at unity, \(1=p+q\) with \(p,q\in\Lambda\), are exactly the pairs obtained from the three identities
\[1=\lambda^b-\lambda^a=\lambda^{b-a}-\lambda^{-a}=\lambda^{-b}+\lambda^{a-b}\]
(in both orders of \(p,q\)), as \((b,a)\) runs over \(T(\lambda)\): six ordered pairs for each \((b,a)\) with \(a>0\), and three for \((b,a)=(n,0)\) (\(\lambda^n=2\)), where the first two identities coincide and the third has \(p=q=\lambda^{-n}=1/2\) \cite[Table~1(a)]{CampolinaMailybaev2021}. Every triad is \(k\) times a triad at unity, for some \(k\in\Lambda\).

\end{lemma}

\emph{Proof.} \(p,q\) cannot both be negative. If both are positive, \(1=\lambda^i+\lambda^j\) with \(i\le j\) gives \(\lambda^{-i}=1+\lambda^{j-i}\), i.e.~\((b,a)=(-i,j-i)\in T(\lambda)\) and \(\{p,q\}=\{\lambda^{-b},\lambda^{a-b}\}\). Otherwise \(1=\lambda^i-\lambda^j\) with \(i>j\). If \(j\ge0\), then \((b,a)=(i,j)\in T(\lambda)\). If \(j<0\), multiplying by \(\lambda^{-j}\) gives \(\lambda^{i-j}-\lambda^{-j}=1\), so \((b,a)=(i-j,-j)\in T(\lambda)\) and \(1=\lambda^{b-a}-\lambda^{-a}\). Conversely, each identity is a triad. The last claim holds because \(\Lambda\) is a group and \(k=p+q\iff1=p/k+q/k\). \qedend{$\square$}

%
\setcounter{theorem}{2}\begin{lemma}[{non-degeneracy criterion; made explicit, implicit in \cite[proof of Thm.~1]{CampolinaMailybaev2021}}]\label{r:10.3} Let \(g\) be the gcd of all entries of all pairs in \(T(\lambda)\) (with \(g=0\) if \(T(\lambda)=\emptyset\)). Then \(\Lambda\) is non-degenerate iff \(g=1\).

\end{lemma}

\emph{Proof.} If \(T(\lambda)=\emptyset\), there are no triads by Lemma~\ref{r:10.2}, so \(\Lambda\) is degenerate. Otherwise, by Lemma~\ref{r:10.2} the exponents of the three nodes of any triad agree modulo \(g\). So the exponent class modulo \(g\) is constant on components of \(G_\lambda\), and \(\lambda^0,\lambda^1\) lie in different components when \(g>1\). Conversely, suppose \(g=1\). Write \(\sigma\lambda^n\sim\sigma'\lambda^{n'}\) for adjacency. For \((b,a)\in T(\lambda)\), the triad \(\lambda^b=1+\lambda^a\), scaled by \(\pm\lambda^n\), gives the same-sign edges \(\sigma\lambda^n\sim\sigma\lambda^{n+a}\) and \(\sigma\lambda^n\sim\sigma\lambda^{n+b}\). The triad \(1=\lambda^b+(-\lambda^a)\) gives the sign-changing edge \(\sigma\lambda^n\sim-\sigma\lambda^{n+a}\). With the same-sign edge back by \(-a\), this joins \(\sigma\lambda^n\) to \(-\sigma\lambda^n\). The same-sign edges change the exponent by any integer combination of the entries of pairs in \(T(\lambda)\), and these combinations are all of \(\mathbb Z\) because \(g=1\). So \(G_\lambda\) is connected. \qedend{$\square$}

%

\emph{Proof of Theorem~\ref{r:10.1}.} Combine Lemma~\ref{r:10.3} with Lemma~\ref{r:4.3}, whose proof rests on Lemma C. Item 1 of Lemma~\ref{r:4.3} is degenerate. In item 2, \(g=n\), so the lattice is non-degenerate iff \(n=1\), i.e.~\(\lambda=2\). In item 3, \(g=\gcd(n,m)\). In item 4, \(g=d\), and \(d=1\) gives \(\lambda=\varphi\), the case \((a,b)=(1,2)\) of item 3 above. In item 5, \(g=d\), and \(d=1\) gives \(\lambda=\rho\). The triads are listed by Lemma~\ref{r:10.2}, and \(|T(\lambda)|\) is given by Lemma~\ref{r:4.3}. \qedend{$\square$}

\setcounter{theorem}{3}\begin{remark}\label{r:10.4} C--M's degenerate case \(\lambda=\sigma^{1/m}\), \(m=2,\dots,5\) \cite[Lemma~3(b)]{CampolinaMailybaev2021} becomes \(\lambda=\rho^{1/d}\) for every \(d\ge2\). With Lemma C, the step of their Corollary~7 that uses Lemma~3 holds for all \(\lambda>1\): the relations \((b,a)\) and \((m,b)\) used there cannot both lie in \(T(\lambda)\). By Lemma C this would need the upper entry of one pair of \(\{(3d,d),(5d,4d)\}\) to equal the lower entry of the other, and that never happens. A lower exponent \(0\) is excluded by the case \(m=0\) of Lemma C. The remaining input of Corollary~7 is \cite[Thm.~6]{CampolinaMailybaev2021} (the form (12)--(13) of the product), together with the existence of a relation \(\lambda^b-\lambda^a=1\) taken from the proof of \cite[Thm.~1]{CampolinaMailybaev2021}. Neither the statement nor the (sketched) proof of \cite[Thm.~6]{CampolinaMailybaev2021} uses \(\lambda\ge1.05\) or Lemma~3 directly; they use it only through the hypothesis that \(\Lambda\) is one of the lattices of \cite[Thm.~1]{CampolinaMailybaev2021} with the triads of Table~1. By Theorem~\ref{r:10.1} this hypothesis holds for every non-degenerate lattice with \(\lambda>1\). Thus Theorem~6 and Corollary~7 extend to every such lattice, provided the linear-algebra step in the proof of \cite[Thm.~6]{CampolinaMailybaev2021}, which depends only on the triads at unity, is accepted as stated there.

\end{remark}

\newpage
\raggedbottom
\section{Numerical verification}\label{sec:11}

Finite computations do not prove statements about all exponents. They are reported only as independent checks of the proofs above. Exact computations are separated from heuristic ones. The values \(N(\rho)=5\) and \(N(\varphi)=4\), including maximality, are certified exactly, and so are the complete sets \(T(x)\) and the values \(N(x)\) for all \(1818\) bases defined by the input polynomials \(X^n-X^m-1\), \(0\le m<n\le60\); the tolerance-based audit over other bases is heuristic.

\textbf{Exact (certified).}\par\nopagebreak[4]

{\footnotesize
\begin{center}
\begin{tabular}{|>{\raggedright\arraybackslash}p{0.23\textwidth}|>{\raggedright\arraybackslash}p{0.24\textwidth}|>{\raggedright\arraybackslash}p{0.12\textwidth}|>{\raggedright\arraybackslash}p{0.24\textwidth}|}
\hline
Check & Range & Result & Source \\ \hline
All pairs of distinct trinomials \(X^n-X^m-1\): exact \(\gcd\) in \(\mathbb Z[X]\) (no numerical filter), rational real-root isolation and Sturm count on \((1,\infty)\) & \(1\le m<n\le60\); \(1770\) trinomials, \textbf{\(1\,565\,565\) pairs} & \(5345\) non-constant gcds; \textbf{\(12\) pairs with a common root \(>1\)}, exactly \(\{(3d,d),\allowbreak(5d,4d)\}\), \(d=1,\dots,12\); \textbf{\(0\) counterexamples} & \nolinkurl{scripts/paperA_verify_cert.py} (SymPy 1.14.0, 91.2 s); an earlier run of \nolinkurl{scripts/paperA_verify.py} with gcd over \(\mathbb Q\) gave the same counts (885.9 s). For monic polynomials the gcds over \(\mathbb Z\) and \(\mathbb Q\) agree. \\ \hline
\end{tabular}
\end{center}
}

{\footnotesize
\begin{center}
\begin{tabular}{|>{\raggedright\arraybackslash}p{0.23\textwidth}|>{\raggedright\arraybackslash}p{0.24\textwidth}|>{\raggedright\arraybackslash}p{0.12\textwidth}|>{\raggedright\arraybackslash}p{0.24\textwidth}|}
\hline
Check & Range & Result & Source \\ \hline
\(N(\rho)=5\), \(N(\varphi)=4\): complete list of step sequences (four points: \(5\) of \(16\) patterns, exactly \eqref{eq:7.1}; five points: \((-4,1,1)\), \((-1,-1,4)\); six points: \(0\) of \(256\); \(\varphi\): \((-1,1)\), then \(0\) of \(8\)); no six-point set for \(\rho\) and no five-point set for \(\varphi\) & exact in \(\mathbb Q[X]/(M)\) with interval sign certificates, no tolerance; completeness from the global bound on \(T(q)\) (Proposition~\ref{r:4.4}), not from a window; independent upper bounds via \(\mathbb Z[\rho]\to\mathbb F_5\) and \(\mathbb Z[\varphi]\to\mathbb F_4\) (Remark~\ref{r:9.5}) & all pass & \nolinkurl{paper_a/theorem_a_cert.py} (0.5 s). The certificate uses the representative \(S_\rho=\{0,\rho^2,\rho^4,\rho^5,\rho^7\}=\rho^2E'_\rho\) of the class of \(E_\rho\) (end of Section~\ref{sec:7}). \\ \hline
\end{tabular}
\end{center}
}

{\footnotesize
\begin{center}
\begin{tabular}{|>{\raggedright\arraybackslash}p{0.23\textwidth}|>{\raggedright\arraybackslash}p{0.24\textwidth}|>{\raggedright\arraybackslash}p{0.12\textwidth}|>{\raggedright\arraybackslash}p{0.24\textwidth}|}
\hline
Check & Range & Result & Source \\ \hline
Lemma~\ref{r:3.1}, Proposition~\ref{r:3.3}, Lemma~\ref{r:3.4}: \(h_f\) irreducible, \(C_f=C_F(X^d)\) with \(C_F\in\{1,\Phi_6\}\), \(d=\gcd(n,m)\) & \(1\le m<n\le40\) & no failure & \nolinkurl{triage_checks.py} \\ \hline
Step 5 multiset equation & \(a\le300\) & only \((a,b,e)=(3,1,4)\) & \nolinkurl{triage_checks.py} \\ \hline
\(T(\rho)\), \(T(\varphi)\) (Prop. 4.4), table \eqref{eq:7.1}, distances of \(E_\rho,E'_\rho,E_\varphi\), reflection identity & exact in \(\mathbb Q[X]/(M)\) & all pass & \nolinkurl{triage_checks.py} \\ \hline
\end{tabular}
\end{center}
}

The predicted value 12 is the number of \(d\ge1\) with \(5d\le60\).

\textbf{Exact, earlier script only.}\par\nopagebreak[4]

{\footnotesize
\begin{center}
\begin{tabular}{|>{\raggedright\arraybackslash}p{0.23\textwidth}|>{\raggedright\arraybackslash}p{0.24\textwidth}|>{\raggedright\arraybackslash}p{0.12\textwidth}|>{\raggedright\arraybackslash}p{0.24\textwidth}|}
\hline
Check & Range & Result & Source \\ \hline
\(X^n-2\) against all \(X^b-X^a-1\) (case \(m=0\)) & \(n\le60\), \(0<a<b\le60\); \(106\,200\) gcds & all constant & \nolinkurl{scripts/paperA_verify.py} only (not covered by \nolinkurl{scripts/paperA_verify_cert.py}; the same bases are treated in E3 below, which gives \(T(2^{1/n})=\{(n,0)\}\) for \(n\le60\)). Redundant: the case \(m=0\) of Lemma C follows from Eisenstein's criterion. \\ \hline
\end{tabular}
\end{center}
}

\textbf{Exact certification of the input family \(0\le m<n\le60\).}\par\nopagebreak[4]

For each of the \(1830\) input pairs \((n,m)\) with \(0\le m<n\le60\) let \(x>1\) be the root of \(X^n-X^m-1\) (for \(m=0\) the input polynomial is \(X^n-2\)); these pairs define \(1818\) distinct bases. An exact C++ program built on GMP~6.3.0 \cite{GMP} computes \(T(x)\) and \(N(x)\) for every such \(x\). The values of \(N\) are determined without Theorem A or Lemma C; they are compared with Theorem A only afterwards. E1 repeats the first exact check above with independent code; E2 and E3 extend the second one to every base of the family.

{\footnotesize
\begin{center}
\begin{tabular}{|>{\raggedright\arraybackslash}p{0.27\textwidth}|>{\raggedright\arraybackslash}p{0.21\textwidth}|>{\raggedright\arraybackslash}p{0.35\textwidth}|}
\hline
Check & Range & Result \\ \hline
E1. Exact gcd of every pair of distinct trinomials \(X^n-X^m-1\); Sturm count of its roots in \((1,\infty)\); rational isolators of common roots & \(1\le m<n\le60\): \(1770\) trinomials, \textbf{\(1\,565\,565\) pairs} & \(5345\) non-constant gcds; \textbf{exactly \(12\) pairs with a common root \(>1\)}, namely \(((3d,d),\allowbreak(5d,4d))\), \(d=1,\dots,12\). Coprimality certified modulo \(2\) (\(1\,410\,113\) pairs) or modulo \(65521\) (\(150\,104\) pairs); the other \(5348\) pairs by exact Euclid \\ \hline
E2. \(T(\rho)\) and \(T(\varphi)\) determined globally; all step words; maximality & all words over \(\pm D(q)\); accepted windows also reduced in \(\mathbb Q[X]/(X^3-X-1)\), resp.\ \(\mathbb Q[X]/(X^2-X-1)\) & \(T(\rho)=\{(3,1),(5,4)\}\); four points: \(5\) of \(16\) words, exactly \eqref{eq:7.1}; five points: \((-4,1,1)\), \((-1,-1,4)\) of \(64\); six points: \(0\) of \(256\); \textbf{\(N(\rho)=5\)}. \(T(\varphi)=\{(2,1)\}\); four points: only \((-1,1)\); five points: \(0\) of \(8\); \textbf{\(N(\varphi)=4\)} \\ \hline
E3. Complete \(T(x)\) and \(N(x)\) for every input root & \(1830\) input pairs, \(1818\) distinct bases & \(N=3,4,5\) for \(1768,30,32\) input pairs (\(1768,30,20\) bases); \textbf{\(0\) discrepancies with Theorem A}. Relations with \(n>60\) occur exactly for \(x=\rho^{1/d}\), \(13\le d\le20\); the largest exponent is \(100\), in \(T(\rho^{1/20})=\{(60,20),(100,80)\}\) \\ \hline
\end{tabular}
\end{center}
}

\emph{Completeness.} Each input root is enclosed in a rational interval of width \(2^{-96}\) by integer bisection, with exact endpoint signs. For each \(x\) the program certifies integers \(M,K\) with
\[x^M(x-1)>1,\qquad x^K>2,\]
using outward-rounded rational enclosures of the powers of \(x\). Write a relation as \(x^m(x^k-1)=1\) with \(k=n-m\ge1\). Since \(x^k-1\ge x-1\) and \(x^m\ge1\), it forces \(m<M\) and \(x^k\le2\), i.e.~\(k<K\). Hence \(n\le M+K-2\) for every relation, including those with \(n>60\); the largest bounds are \(M=386\) and \(K=61\), so \(n\le445\) for the whole family. Every candidate \((n',m')\) in this rectangle is either excluded because the enclosures of \(x^{n'}\) and \(1+x^{m'}\) are strictly disjoint, or decided exactly: it is a relation if and only if the gcd of \(X^{n'}-X^{m'}-1\) with the input polynomial has a root in \((1,\infty)\), counted by Sturm's theorem. The input polynomial \(X^n-X^m-1=X^m(X^{n-m}-1)-1\) is strictly increasing on \((1,\infty)\), since \(X^m\) is positive and non-decreasing and \(X^{n-m}-1\) is positive and strictly increasing there. It takes the value \(-1\) at \(1\) and tends to \(+\infty\), so its only root in \((1,\infty)\) is the isolated root \(x\). Any root of the gcd in this interval is therefore \(x\). No candidate is accepted because two enclosures are close. Given \(T(x)\), every step of an admissible set lies in \(\pm D(x)\) (Lemma~\ref{r:4.1}). All words over this alphabet are tested window by window with the exact rule of Lemma~\ref{r:4.1}, up to the first size with no admissible word; since subsets of admissible sets are admissible, no larger size occurs. In E1, coprimality modulo \(2\) or modulo the prime \(65521\) implies coprimality over \(\mathbb Q\): a common factor can be taken monic in \(\mathbb Z[X]\) (Gauss's lemma), and it keeps its degree modulo every prime. These certificates are exact, not probabilistic.

The Lean part uses Lean~4.19.0 \cite{Lean4} and Mathlib~v4.19.0 \cite{Mathlib}. It contains no \texttt{sorry}, no new axioms and no \texttt{native\_decide}. For each of the \(1818\) relation lists supplied explicitly by the C++ program, Lean uses \texttt{decide} to check \texttt{maxSize} in the finite step model: a valid word exists at the claimed size and none exists at the next size.

This is an independent implementation (C++/GMP, own exact polynomial arithmetic) with a new global completeness argument, not a blind replication: the target counts were known from the earlier audit. The tables and generated Lean source were reproduced byte-for-byte by an independent run on Linux (GCC 16.2, GMP 6.3.0), after CRLF-to-LF normalisation of the Windows outputs, and cross-checked by a separate Python/SymPy implementation. Lean also checks the \(\rho/\varphi\) tables and the global exponent-bound lemma over \(\mathbb R\). The \(\rho/\varphi\) tables depend on no axioms; the lemma over \(\mathbb R\) uses only the standard axioms \texttt{propext}, \texttt{Classical.choice} and \texttt{Quot.sound}. Root isolation, the gcd/Sturm decisions and the general semantic bridge from the combinatorial model to admissible subsets of \(\mathbb R\) are not formalised end to end; they rest on the exact code and the argument above. We do not claim a full formalisation of Theorem~A in Lean.

The code and tables for Section~\ref{sec:11} and for the earlier audit are included as ancillary files with this preprint, in the directories \nolinkurl{anc/leon_cert} and \nolinkurl{anc/wczesniejszy_audyt}.

\textbf{Heuristic (not certified).} \nolinkurl{paper_a/theorem_a_audit.py} uses 320-digit arithmetic with a relative tolerance and a maximum-clique search in a bounded window. It agreed with Theorem A on \(0\le m<n\le60\) (1830 pairs \((n,m)\), i.e. 1818 distinct bases, since \((3d,d)\) and \((5d,4d)\) give the same base for \(d\le12\); by pairs: 1768 with \(N=3\), 30 with \(N=4\), 32 with \(N=5\)), on \(\varphi^{1/d},\rho^{1/d}\), \(d\le12\), and on a sample of transcendental and other bases. Because the membership test uses a tolerance, even its lower bounds are not certified: for \(x=2+10^{-300}\) the tolerance test would accept \(x-1=x^0\). The audit is evidence only. For the input family \(0\le m<n\le60\) its claims are replaced by the exact certification above, which is a separate computation; it does not validate the tolerance test or the sampled bases.

\section{Related work}\label{sec:12}

\begin{itemize}
\tightlist
\item
  \textbf{Lenstra's constant and exceptional units.} Nagell introduced exceptional units \cite{Nagell1964,Nagell1970}. Lenstra defined \(M(K)\) and used it to find Euclidean fields \cite{Lenstra1977}. Leutbecher--Martinet computed \(M\) for quadratic and many cubic fields and stated Conjecture 6.1.7 \cite{LeutbecherMartinet1982}; Martinet's erratum \cite{Martinet2013erratum} corrects Prop. 4.1.2. Our \(N(x)\) is \(M(\mathbb Q(x),\pm x^{\mathbb Z})\) (Proposition~\ref{r:9.1}).
\item
  \textbf{Trinomials.} Selmer \cite{Selmer1956} (for \(X^n\pm X\pm1\)), Tverberg \cite{Tverberg1960} (for \(X^n\pm X^m\pm1\)) and Ljunggren \cite{Ljunggren1960} describe the factorisation of \(\{\pm1\}\)-trinomials; see \cite[Lemma~4.1]{BoydMartinThom2015} for a modern statement and \cite{KoleyReddy2019} for a correction of the sign in \cite[Thm.~3]{Ljunggren1960}. Aarts--Fokkink--Kruijtzer \cite{AartsFokkinkKruijtzer2001} proved that \(\varphi\) and \(\rho\) are the only \emph{morphic numbers}; their final computation is the special case of our Step 5. Bilu--Luca \cite{BiluLuca2019} show that, apart from obvious exceptions, the number of trinomials vanishing at a given finite set of complex numbers that splits into at least three classes modulo roots of unity is bounded by an absolute constant; Lemma C is an exact statement for the family \(X^n-X^m-1\) and a single real root. 
\item
  \textbf{Logarithmic lattices.} Campolina--Mailybaev \cite{CampolinaMailybaev2021} introduced logarithmic lattices for fluid models. They classified non-degenerate lattices for \(\lambda\ge1.05\) with validated numerics, and conjectured the general case (Remark 2), proved here as Theorem~\ref{r:10.1}.
\item
  \textbf{Unit equations.} The equation \(x^n-x^m=1\) is a unit equation \(u+v=1\) in the group \(\pm x^{\mathbb Z}\); see Evertse--Győry \cite{EvertseGyory2015} for the general theory. The general bounds there are far from the sharp count obtained here.
\item
  \textbf{Earlier work.} \cite{Przybylski2026GQ}, due to the first author, proves \(N(\varphi)=4\), the uniqueness of the four-point set \cite[Thm.~2$'$(ii)]{Przybylski2026GQ}, and the rigidity of \(\varphi\) among bases admitting four points with four distinct distances.
\end{itemize}

\section*{Author contributions}
M.P. posed the problem, proved the results and wrote the manuscript. L.P. designed and implemented the exact computer certification of Section~\ref{sec:11} (C++/GMP, Lean 4/Mathlib), including the global exponent bounds, and checked the computational claims. Code was developed with the assistance of an AI coding tool; all outputs were verified by the authors. Both authors approved the final version.

\printbibliography
\end{document}